\documentclass[10pt,reqno]{amsart}
\usepackage[T1]{fontenc}
\usepackage{tikz}
\usepackage{amsmath,amssymb,amsthm,mathtools}
\usepackage{lmodern}
\usepackage[expansion=false]{microtype}
\usepackage[hidelinks,hypertexnames=false]{hyperref}
\makeatletter
\g@addto@macro\normalsize{%
  \setlength{\abovedisplayskip}{9pt plus 2pt minus 1pt}%
  \setlength{\belowdisplayskip}{10pt plus 2pt minus 1pt}%
  \setlength{\abovedisplayshortskip}{4pt plus 1pt}%
  \setlength{\belowdisplayshortskip}{6pt plus 1pt}%
  \setlength{\jot}{5pt}}
\makeatother
\AtBeginDocument{\setlength{\parskip}{3pt plus 1pt minus .5pt}}
\newtheoremstyle{paperresult}{12pt plus 2pt minus 1pt}{9pt plus 2pt minus 1pt}
  {\itshape}{}{\bfseries}{.}{.5em}{}
\theoremstyle{paperresult}
\newtheorem{theorem}{Theorem}[section]
\newtheorem{lemma}[theorem]{Lemma}

\newtheorem*{conjecture}{Conjecture}
\theoremstyle{remark}

\numberwithin{equation}{section}
\newcommand{\R}{\mathbb R}
\newcommand{\Om}{\Omega}

\newcommand{\dd}{\,\mathrm d}
\DeclareMathOperator{\tr}{tr}

\makeatletter
\@ifundefined{subjclassname@2020}{%
  \@namedef{subjclassname@2020}{\textup{2020} Mathematics Subject Classification}%
}{}
\makeatother

\newcommand{\sph}{\mathbb S^2}
\newcommand{\calI}{\mathcal I}
\newcommand{\calQ}{\mathcal Q}
\newcommand{\ind}{\mathbf 1}

\hypersetup{unicode=true,
  pdftitle={The Szeg\H{o}\textendash Weinberger Inequality on the Two-Sphere for Areas up to 2\unichar{960}},
  pdfauthor={Zhengchao Ji},
  pdfsubject={Maximization of the first positive Neumann eigenvalue on the unit two-sphere}}
\title[The Szeg\H{o}--Weinberger inequality on the two-sphere]
{The Szeg\H{o}--Weinberger Inequality\\
 on the Two-Sphere for Areas up to \(\boldsymbol{2\pi}\)}
\DeclareRobustCommand{\authoraffiliation}{%
  Department of Mathematics, China Jiliang University\\
  Hangzhou 310018, People's Republic of China\\
  E-mail: \href{mailto:jizhengchao@zju.edu.cn}{jizhengchao@zju.edu.cn}}
\author[Zhengchao Ji]{Zhengchao Ji\\\authoraffiliation}
\date{}
\begin{document}

\begin{abstract}
We prove that, among Lipschitz domains of fixed area at most \(2\pi\)
on the unit two-sphere, the first positive Neumann eigenvalue is
maximized precisely by spherical caps. Our trial functions combine
the extended cap eigenfunctions with the gradient of a solution of
Poisson's equation. This result answers a question of Bucur,
Laugesen, Martinet and Nahon.
\end{abstract}

\maketitle

\section{Introduction}\label{sec:intro}

Let \(\Om\) be a connected Lipschitz domain on the unit sphere
\(\sph\subset\R^3\). We denote by
\(0=\mu_0(\Om)<\mu_1(\Om)\leq\mu_2(\Om)\leq\cdots\)
the eigenvalues, counted with multiplicity, of the Neumann problem
\[
 -\Delta u=\mu u\quad\text{in }\Om,\qquad
 \frac{\partial u}{\partial\nu}=0\quad\text{on }\partial\Om .
\]
Here \(\Delta\) is the Laplace--Beltrami operator and \(\nu\) is the
outward unit normal to the boundary in \(\sph\).
Let \(B_\theta\) denote a spherical cap of geodesic radius \(\theta\).
We study the inequality
\begin{equation}\label{eq:comparison}
 \mu_1(\Om)\leq\mu_1(B_\theta),\qquad
 |\Om|=|B_\theta|=2\pi(1-\cos\theta)=m .
\end{equation}
For an arbitrary nonempty open set \(\Om\subset\sph\), let
\begin{equation}\label{eq:rayleigh}
 \mu_1(\Om)=
 \inf_{\substack{u\in H^1(\Om)\setminus\{0\}\\ \int_\Om u=0}}
              \frac{\int_\Om|\nabla u|^2}{\int_\Om u^2} .
\end{equation}
For connected Lipschitz domains, \eqref{eq:rayleigh} gives the first
positive Neumann eigenvalue. If \(\Om\) is disconnected, then
\(\mu_1(\Om)=0\).

The Euclidean analogue of \eqref{eq:comparison} is the
Szeg\H{o}--Weinberger inequality. In 1954, Szeg\H{o} \cite{Szego}
proved the inequality for simply connected planar domains by
conformal transplantation. In 1956, Weinberger \cite{Weinberger}
removed the assumption of simple connectivity and proved the
inequality in every dimension. He extended the first positive
eigenfunctions of the ball by keeping their boundary values constant
along rays and chose the center of the ball so that the extensions
had mean zero on the given domain.

\subsection{The inequality on the sphere}
In 1972, Bandle \cite{Bandle} extended Szeg\H{o}'s method to simply
connected surfaces with an upper bound on the Gaussian curvature.
On \(\sph\), her result gives \eqref{eq:comparison} for simply
connected domains of area at most \(2\pi\). For simply connected
Lipschitz domains, Langford and Laugesen \cite[Theorem~1.1]{LL}
established \eqref{eq:comparison} up to \(16/17\) of the area of
the sphere. Provenzano and Savo \cite[Theorem~1.1]{PS} proved the
inequality for all \(0<m<4\pi\) under the same topological assumption.
The stronger comparison for the harmonic mean of the first two
positive Neumann eigenvalues holds throughout this range as well.
See Chen and Yang \cite{CY} for smooth simply connected domains
and Hu, Liu, Wu and Zou \cite[Theorem~1.1]{HLWZ} for simply
connected Lipschitz domains.

For domains of arbitrary connectivity, Chavel \cite[p.~80]{Chavel}
observed that Weinberger's method gives \eqref{eq:comparison} if
\(\Om\) lies in a cap of radius \(\pi/4\).
In 1995, Ashbaugh and Benguria \cite[Theorem~5.1]{AB}
proved the inequality for domains contained in a hemisphere of
\(\mathbb S^n\), \(n\geq2\).

Bucur, Martinet and Nahon \cite[Theorem~2 and Corollary~3]{BMN}
showed that, for \(m<2\pi\), it suffices that \(\sph\setminus\Om\)
contain a cap of area \(m\). They first proved that the union of
two disjoint equal caps maximizes \(\mu_2\) at fixed area, with
the zero eigenvalue of the union counted twice. They applied this
bound to the union of \(\Om\) and a cap of area \(m-\varepsilon\)
inside the complementary cap, and let \(\varepsilon\) tend to zero.

The equatorial band \(\{x\in\sph:|x_3|<2/5\}\)
is doubly connected and has area \(8\pi/5<2\pi\). Each component
of its complement has area \(6\pi/5\). Therefore, the complement
contains no cap of the same area as the band.

\subsection{The conjecture and the main result}
Langford and Laugesen \cite[Conjecture~1.3]{LL} conjectured that a
geodesic ball maximizes the first positive Neumann eigenvalue among
Lipschitz domains of prescribed volume on \(\mathbb S^n\), \(n\geq2\).
They also proposed restricting the volume to at most half that of
the sphere. In their 2022 preprint, Bucur,
Martinet and Nahon \cite[Section~5, Q1]{BMN} asked whether the
condition on the complement could be removed for \(m<2\pi\).

For large areas, Martinet's numerical results
\cite[Figs.~15--17]{Martinet} indicated that a multiply connected
domain could have a larger eigenvalue than the cap.
Bucur, Laugesen, Martinet and Nahon \cite[Theorem~1]{BLMN}
disproved \eqref{eq:comparison} for a range of areas above \(2\pi\)
by removing four small ellipses from a spherical cap.
Provenzano and Savo \cite[Theorem~1.2]{PS} obtained counterexamples
of area close to \(4\pi\) by removing two small equal caps about
antipodal points. In every dimension \(n\geq3\), Hu, Liu, Wu and Zou
\cite[Theorem~1.3]{HLWZ} constructed counterexamples of volume
greater than half that of the sphere.

The first open problem in \cite[p.~1315]{BLMN} concerns the
inequality under the area constraint alone.

\begin{conjecture}[Bucur, Laugesen, Martinet and Nahon]
Let \(0<\theta\leq\pi/2\). For every domain \(\Om\subset\sph\)
of area \(|B_\theta|\), we have
\[
                       \mu_1(\Om)\leq\mu_1(B_\theta) .
\]
\end{conjecture}

Our main result establishes the conjecture for arbitrary open sets
and characterizes equality for Lipschitz domains.

\begin{theorem}\label{th:global}
Let \(\Om\subset\sph\) be open and \(0<|\Om|=|B_\theta|\leq2\pi\).
Then \(\mu_1(\Om)\leq\mu_1(B_\theta)\). If equality holds, there is
a spherical cap \(C\) of radius \(\theta\) such that
\(|\Om\mathbin{\triangle}C|=0\).
For Lipschitz domains, equality holds if and only if \(\Om\) is a
spherical cap.
\end{theorem}

In particular, if \(|\Om|=2\pi\), then \(\mu_1(\Om)\leq2\).
Among Lipschitz domains of this area, only hemispheres attain
equality.

\subsection{Outline of the proof}
The mass transplantation argument of Bucur, Martinet and Nahon
also applies to Rayleigh quotients with the same density in the
Dirichlet integral and the squared norm. Their numerical example
\cite[Section~5, Table~1 of the preprint]{BMN} suggests that the
weighted inequality can fail for a strictly positive density on
the sphere with total mass less than \(2\pi\).

For a cap \(C\) of area \(m\), let \(Y=\nabla h\), where
\[
               \Delta h=\ind_\Om-\ind_C\quad\text{on }\sph .
\]
We write \(X(x)=x\) and let \(D\) denote Euclidean differentiation
along the sphere. By the integrated Bochner formula and the identity
\(\ind_\Om^2=\ind_\Om\),
\[
 \int_{\sph}|DY|^2
 =\int_{\sph}(\ind_\Om-\ind_C)^2
 =2|\Om\setminus C|
 =2\int_{\Om\setminus C}DX:DY .
\]
The last equality uses \(DX:DY=\Delta h\), where the colon denotes
the inner product of the differentials.

We take the center of \(C\) as the north pole and construct a
map \(F\) whose first two components on \(C\) span
the eigenspace of \(\mu_1(C)\). Outside \(C\), the map \(F\)
agrees with \(X\) up to a translation. In the expansion of
the Dirichlet integral of \(F-Y\), we write
\(\int_\Om|DY|^2=\int_{\sph}|DY|^2-\int_{\Om^c}|DY|^2\).
The first term on the right cancels the mixed term on
\(\Om\setminus C\).

Assuming \(\mu_1(\Om)\geq\mu_1(C)\), we choose the center of \(C\)
and the axial component of \(F\) so that \(F-Y\) has mean zero on
\(\Om\) (Section~\ref{sec:center}). If \(|C\setminus\Om|>0\),
Section~\ref{sec:identity} yields
\[
 \int_\Om |D(F-Y)|^2 < \mu_1(C)\int_\Om |F-Y|^2 ,
\]
contrary to \eqref{eq:rayleigh} applied to the components of \(F-Y\).

\section{The cap eigenfunctions and Poisson's equation}\label{sec:pot}

Let \(C\) be the spherical cap with center \(\xi\in\sph\) and radius
\(0<\theta\leq\pi/2\). In polar coordinates \((r,\phi)\) about \(\xi\),
the height function is \(z=X\cdot\xi=\cos r\). The cap is given by
\[
 C=\{z>a\},\qquad a=\cos\theta,\qquad \tau=1-a^2 .
\]
We write
\[
 X_\perp=X-z\xi,\qquad e=\nabla z=\xi-zX,\qquad t=|e|^2=1-z^2 .
\]
Let \(\lambda=\mu_1(C)\) and
\(p=m/(4\pi)=(1-a)/2\), where \(m=|\Om|=|C|\).
Integration on the sphere is with respect to surface area.
For a measurable set \(E\subset\sph\), put
\[
 \calI_E(u)=\frac1m\int_E u,\qquad
 \bar u=\calI_\Om(u),\qquad c=\bar X .
\]
Since the area element in height and azimuthal coordinates is
\(\dd z\dd\phi\), we have \(\calI_C(z)=(1+a)/2=1-p\).
Here \(c\) and \((1-p)\xi\) are the centroids of \(\Om\) and \(C\),
respectively.

\subsection{The radial factor}
By \cite[Proposition~2]{BLMN}, the first positive Neumann eigenspace of
\(C\) is spanned by \(g(r)\cos\phi\) and \(g(r)\sin\phi\), where
\(g>0\) on \((0,\theta]\) and
\begin{equation}\label{eq:radial}
 -(\sin r\,g')'+\frac{g}{\sin r}=\lambda\sin r\,g,\qquad
 g(0)=g'(\theta)=0 .
\end{equation}
We normalize \(g\) by \(g(\theta)=\sin\theta\) and set
\[
        g(r)=\sin r\,R(z),\qquad
        T(z)=g'(r)=zR(z)-tR'(z) .
\]
The two eigenfunctions are the components of \(R(z)X_\perp\)
in an orthonormal basis of \(\xi^\perp\). The indicial roots of
\eqref{eq:radial} at \(r=0\) are \(1\)
and \(-1\). The regular solution has a convergent odd power series
with positive linear coefficient. Thus \(R\) is smooth and positive
up to \(z=1\). In terms of \(z\), \eqref{eq:radial} becomes
\begin{equation}\label{eq:R}
 tR''-4zR'+(\lambda-2)R=0,\qquad
 R(a)=1,\qquad R'(a)=\frac a\tau .
\end{equation}
Since \((t^2R')'=-(\lambda-2)tR\), integration gives
\begin{equation}\label{eq:intR}
          t^2R'(z)=(\lambda-2)\int_z^1(1-u^2)R(u)\dd u .
\end{equation}

An upper bound on \(R\) in \eqref{eq:intR} at \(z=a\) gives
a lower bound on \(\lambda\).

\begin{lemma}\label{lem:R}
For \(a\leq z\leq1\), we have
\begin{equation}\label{eq:smallR}
 1\leq R(z)\leq1+\min\left\{\frac{a(z-a)}{2p},\frac23\right\},\qquad
 R'\geq0,\qquad T\geq0,\qquad
 \lambda\geq2+\frac{3a}{4p} .
\end{equation}
\end{lemma}

\begin{proof}
At \(z=a\), \eqref{eq:intR} becomes
\[
               a\tau=(\lambda-2)\int_a^1 tR\dd z .
\]
If \(a=0\), then \(\lambda=2\) and \(R\equiv1\).
We may now assume that \(a>0\).
The last identity gives \(\lambda>2\), and \eqref{eq:intR} yields
\(R'>0\) on \([a,1)\). For \(P=R'/R\), equation
\eqref{eq:R} yields
\[
 tP'=4zP-(\lambda-2)-tP^2,\qquad
 P(1)=\frac{\lambda-2}{4},\qquad
 P'(1)=-\frac{(\lambda-2)(\lambda+6)}{48} .
\]
The last equality follows by differentiating the equation for \(P\)
at \(z=1\). At every interior zero of \(P'\), we have
\(tP''=4P+2zP^2>0\). Hence \(P'\) can change sign only from
negative to positive. Since \(P'(1)<0\), \(P\) is decreasing.
In particular, \(tP\leq\tau P(a)=a\), which gives
\(T(z)=R(z)(z-tP(z))\geq0\).

Let \(x=(z-a)/(2p)\). Integrating \(P\leq P(a)\) and using
\(2(y-1)/(y+1)\leq\log y\) for \(y\geq1\), we get
\[
 \frac{2(R(z)-1)}{R(z)+1}\leq\log R(z)\leq\frac{ax}{1+a}.
\]
Rearranging gives
\[
 R(z)-1\leq\frac{2ax}{2+2a-ax}
      \leq\frac{2ax}{2+a}\leq\min\{ax,2/3\}.
\]
In particular,
\[
 \frac1{2p\tau}\int_a^1 tR\dd z
 \leq\int_0^1(1-x)\frac{1+a+2px}{1+a}(1+ax)\dd x
 =\frac{8+7a+a^2}{12(1+a)}\leq\frac23 .
\]
We substitute this estimate into the identity at \(z=a\) to
obtain the lower bound on \(\lambda\).
\end{proof}

\subsection{Integral identities on the sphere}
For an \(\R^3\)-valued map \(V\) on the sphere, \(D_vV\) denotes
its Euclidean derivative in the tangent direction \(v\).
In a local orthonormal frame \(E_1,E_2\), set
\[
        DU:DV=\sum_{i=1}^2D_{E_i}U\cdot D_{E_i}V,\qquad
        |DV|^2=DV:DV .
\]
We use Poisson's equation twice, first to estimate the centroid
of \(\Om\) and then to compare \(\Om\) with \(C\).

\begin{lemma}\label{lem:poisson}
Let \(f\in L^\infty(\sph)\) have integral zero. For the solution of
\(\Delta h=f\) with \(\int_{\sph}h=0\), write
\[
            Y=\nabla h,\qquad H=\nabla^2h,\qquad G=Y\cdot\xi .
\]
Then, almost everywhere on \(\sph\),
\begin{equation}\label{eq:point}
       DX:DY=f,\qquad |DY|^2=|H|^2+|Y|^2,\qquad G^2\leq t|Y|^2 .
\end{equation}
Moreover,
\begin{gather}
 \int_{\sph}|DY|^2=\int_{\sph}f^2 , \label{eq:bochner}\\[2pt]
 \int_{\sph}fY=0,\qquad
 \int_{\sph}Y=-\int_{\sph}fX,\qquad
 \int_{\sph}f(2G^2-t|Y|^2)=0 . \label{eq:stress}
\end{gather}
\end{lemma}

\begin{proof}
First, assume that \(h\) is smooth. We identify \(H\) with the
corresponding symmetric endomorphism of the tangent plane.
For a tangent vector \(v\), the Gauss formula gives
\(D_vY=Hv-(Y\cdot v)X\). Together with \(D_vX=v\),
\(\tr H=f\) and \(G=Y\cdot e\), this proves \eqref{eq:point}.
Since the Ricci tensor of the unit two-sphere equals its metric,
\(\operatorname{div}H=\nabla f+Y\). Thus
\[
        \operatorname{div}(fY-HY)=f^2-|H|^2-|Y|^2 .
\]
Integrating over \(\sph\), we get \eqref{eq:bochner}.

The height function satisfies \(\nabla^2z=-zI\) and \(\Delta z=-2z\),
where \(I\) denotes the identity on the tangent plane. It follows
that \(\nabla G=He-zY\), and integration by parts gives
\[
 \int_{\sph} fG
 =-\frac12\int_{\sph}\nabla|Y|^2\cdot e+\int_{\sph}z|Y|^2=0 .
\]
As \(\xi\) is arbitrary, \(\int_{\sph}fY=0\).
Similarly, \(\int_{\sph}G=2\int_{\sph}hz=-\int_{\sph}fz\),
which proves the second identity in \eqref{eq:stress}.

We use the coordinate \(s=\operatorname{arctanh}z\) to prove the
last identity. In \((s,\phi)\) coordinates, the metric is
\(t(\dd s^2+\dd\phi^2)\).
Since \(G=h_s\) and \(t|Y|^2=h_s^2+h_\phi^2\), we have
\[
 \int_{\sph}f(2G^2-t|Y|^2)
 =\int_{\R\times\mathbb S^1}
    (h_{ss}+h_{\phi\phi})(h_s^2-h_\phi^2)\dd s\dd\phi .
\]
The terms \(h_{ss}h_s^2\) and \(h_{\phi\phi}h_\phi^2\) integrate
to zero. Integrating the other two terms by parts gives
\(2\int h_s h_\phi h_{s\phi}\) and its negative. The boundary
terms at the two ends vanish since
\(h_s,h_\phi=O(\operatorname{sech}s)\) as \(|s|\to\infty\).

For bounded \(f\), elliptic regularity gives \(h\in H^2(\sph)\).
We choose smooth functions \(h_j\) converging to \(h\) in \(H^2\).
Then \(\Delta h_j\to f\) in \(L^2\) and
\(\nabla h_j\to\nabla h\) in \(L^4\) by Sobolev embedding.
The identities follow by passage to the limit.
\end{proof}

\section{Choice of the cap and the trial functions}\label{sec:center}

For an open set \(E\subset\sph\) and \(V\in H^1(E,\R^3)\), let
\[
           \calQ_E(V)=\calI_E\bigl(|DV|^2-\lambda|V|^2\bigr).
\]
For scalar functions, the same definition applies with \(D\)
replaced by \(\nabla\).

Throughout this section, we assume that \(\mu_1(\Om)\geq\lambda\).
This condition is independent of the center of \(C\), since
\(\lambda=\mu_1(C)\) depends only on \(m\).
Applying \eqref{eq:rayleigh} to the components of \(V-\bar V\),
we obtain
\begin{equation}\label{eq:variational}
  \calQ_\Om(V-\bar V)\geq0\qquad
  \text{for every }V\in H^1(\Om,\R^3).
\end{equation}

\subsection{The centroid of the domain}
For \(f=\ind_\Om-p\), denote the gradient in
Lemma~\ref{lem:poisson} by \(Y_\Om\). We apply
\eqref{eq:variational} to \(X-2pY_\Om\) to obtain a positive
lower bound on \(|c|\), even when \(p=1/2\).

\begin{lemma}\label{lem:centroid}
If \(\mu_1(\Om)\geq\lambda\), then the centroid \(c\) of \(\Om\)
satisfies
\[
                 |c|^2\geq\left(1-\frac{3p}{2}\right)^2+
                         \frac{3}{16\lambda}.
\]
\end{lemma}

\begin{proof}
The first two identities in \eqref{eq:stress} give
\[
       \overline{Y_\Om}=\frac p m\int_{\sph}Y_\Om=-pc .
\]
By \eqref{eq:bochner}, we have
\(\calI_{\sph}(|DY_\Om|^2)=\calI_{\sph}((\ind_\Om-p)^2)=1-p\).
On \(\Om^c\), the Hessian has trace \(-p\), and
\eqref{eq:point} therefore gives \(|DY_\Om|^2\geq p^2/2\).
Since \(|\Om^c|/m=(1-p)/p\), it follows that
\[
           \calI_\Om(|DY_\Om|^2)\leq(1-p)(1-p/2) .
\]
On \(\Om\), we have \(DX:DY_\Om=1-p\) and \(X\cdot Y_\Om=0\).
For \(V=X-2pY_\Om\), this yields
\begin{align*}
 \calI_\Om(|DV|^2)&\leq 2-4p(1-p)+4p^2(1-p)(1-p/2),\\
 \calI_\Om(|V-\bar V|^2)
 &=1+4p^2\calI_\Om(|Y_\Om|^2)-(1+2p^2)^2|c|^2\\
 &\geq1-(1+4p^2)|c|^2 ,
\end{align*}
where the last inequality uses
\(\calI_\Om(|Y_\Om|^2)\geq|\overline{Y_\Om}|^2=p^2|c|^2\).
Substituting these estimates into \eqref{eq:variational}, we get
\begin{equation}\label{eq:centbound}
 \lambda(1+4p^2)|c|^2\geq
 \lambda-2+4p(1-p)-4p^2(1-p)(1-p/2) .
\end{equation}
Since \(\sqrt{1+4p^2}(1-3p/2)\leq(1+p)(1-3p/2)<1\),
the difference \(1-(1+4p^2)(1-3p/2)^2\) is positive.
Collecting the terms containing \(\lambda\) in \eqref{eq:centbound}
and applying the lower bound \(\lambda\geq(3+2p)/(4p)\) from
\eqref{eq:smallR}, we obtain
\[
 (1+4p^2)\left[\lambda\left(|c|^2-
          \left(1-\frac{3p}{2}\right)^2\right)-\frac3{16}\right]
 \geq\frac{(1-2p)(1+15p-16p^2+52p^3)}{16}\geq0 .
\]
The last inequality follows from \(0<p\leq1/2\).
\end{proof}

\subsection{The center of the cap}
For each \(\xi\in\sph\), let \(C=\{z>a\}\) as in
Section~\ref{sec:pot}. Apply Lemma~\ref{lem:poisson} with
\begin{equation}\label{eq:source}
 f=\ind_\Om-\ind_C=\ind_S-\ind_B,\qquad
 B=C\setminus\Om,\qquad S=\Om\setminus C .
\end{equation}
The gradient corresponding to \(\ind_C-p\) is
\(-(1-p)e/(1+z)\) in \(C\) and \(-pe/(1-z)\) outside \(C\).
This follows from \(\Delta v=(tv')'\) for a function of \(z\)
and the continuity of the two expressions across \(z=a\).
By linearity,
\begin{equation}\label{eq:Y}
        Y=Y_\Om+
        \begin{cases}
         (1-p)e/(1+z),&z\geq a,\\
         pe/(1-z),&z\leq a .
        \end{cases}
\end{equation}

We extend \(R\) by \(1\) for \(z<a\) and denote orthogonal projection
onto \(\xi^\perp\) by a subscript~\(\perp\). Since \(e_\perp=-zX_\perp\)
and \(\overline{Y_\Om}=-pc\), equation \eqref{eq:Y} gives
\begin{equation}\label{eq:W}
 \overline{RX_\perp-Y_\perp}=\overline{W(z)X_\perp},\qquad
 W(z)=
 \begin{cases}
  R(z)+1-(1-p)/(1+z),&z\geq a,\\
  1+p/(1-z),&z\leq a .
 \end{cases}
\end{equation}
The two expressions for \(W\) agree at \(a\). We choose \(\xi\)
to make the mean in \eqref{eq:W} vanish while controlling the
difference between \(c\cdot\xi\) and \(1-p\).

\begin{lemma}\label{lem:center}
If \(\mu_1(\Om)\geq\lambda\), then there exists \(\xi\in\sph\)
such that
\[
             \overline{W(z)X_\perp}=0,\qquad
             c\cdot\xi>1-\frac{3p}{2} .
\]
\end{lemma}

\begin{proof}
By Lemma~\ref{lem:R} and \eqref{eq:W},
\(1+p/2\leq W\leq13/6+p/2\).
Put \(w=W/(1+p/2)\). Then \(1\leq w\leq13/6\).
Averaging \((w-1)(13/6-w)\geq0\), we obtain
\[
 \frac{\overline{(W-\bar W)^2}}{\bar W^2}
 \leq\frac{(\bar w-1)(13/6-\bar w)}{\bar w^2}
 =\frac{49}{312}-\frac{(19\bar w-26)^2}{312\bar w^2}
 <\frac3{16}.
\]

Let \(V(\xi)=\overline{W(z)X}/\bar W\).
For each unit vector \(v\),
\(|\nabla(v\cdot X)|\leq1\). Hence \eqref{eq:variational} bounds
the variance of \(v\cdot X\) by \(1/\lambda\).
The Cauchy--Schwarz inequality gives
\[
 |v\cdot(V(\xi)-c)|^2
 =\frac{\big|\overline{(W-\bar W)\,v\cdot(X-c)}\big|^2}{\bar W^2}
 \leq\frac{\overline{(W-\bar W)^2}}{\lambda\bar W^2}
 <\frac3{16\lambda} .
\]
Maximizing over \(v\) and applying Lemma~\ref{lem:centroid}, we obtain
\(|V(\xi)-c|^2<3/(16\lambda)<|c|^2\). In particular, \(V(\xi)\cdot c>0\).

The continuous map \(\xi\mapsto V(\xi)/|V(\xi)|\) takes the closed
hemisphere \(\{\xi:\xi\cdot c\geq0\}\) into its interior.
The hemisphere is homeomorphic to a closed disk. We apply
Brouwer's theorem to obtain a fixed point \(\xi\).
For this choice of \(\xi\),
\(\overline{W(z)X_\perp}=0\) and
\[
     |c_\perp|^2\leq|c-V(\xi)|^2<\frac3{16\lambda}.
\]
By Lemma~\ref{lem:centroid},
\((c\cdot\xi)^2=|c|^2-|c_\perp|^2>(1-3p/2)^2\).
Since \(c\cdot\xi>0\), the assertion follows.
\end{proof}

\subsection{The axial component}
Fix \(\xi\) as in Lemma~\ref{lem:center} and suppose that
\(|B|=|S|>0\). Let \(q=z-a\). Since \(\calI_C(q)=p\),
the difference of the normalized first moments along the axis is
\[
         d=\calI_B(q)-\calI_S(q)=1-p-c\cdot\xi .
\]
We have \(q>0\) on \(B\) and \(q<0\) almost everywhere on \(S\).
Lemma~\ref{lem:center} gives
\begin{equation}\label{eq:d}
 0<\calI_B(q)<d<\frac p2,\qquad
 \gamma:=\frac{d}{p-\calI_B(q)}\in(0,1) .
\end{equation}
We take the axial component of \(F\) on \(C\) to be \(\gamma q\).
With this choice,
\begin{equation}\label{eq:trial}
 F=\begin{cases}
      R(z)X_\perp+\gamma q\xi,&z\geq a,\\
      X-a\xi,&z\leq a,
    \end{cases}
 \qquad U=F-Y .
\end{equation}
Since the two expressions for \(F\) agree on \(\partial C\),
\(F,U\in H^1(\sph,\R^3)\). By \eqref{eq:W} and
Lemma~\ref{lem:center}, \(\overline{U_\perp}=0\).
To compute the mean of \(U\cdot\xi\), let \(q_+=\max\{q,0\}\).
The identity \(\int_{\sph} fY=0\) and integration by parts yield
\[
 \bar G=\calI_C(G)=\calI_{\sph}(\nabla q_+\cdot Y)
       =-\calI_{\sph}(q_+f)=\calI_B(q) .
\]
Therefore,
\[
 \bar U\cdot\xi
 =\gamma\bigl(p-\calI_B(q)\bigr)+\calI_S(q)-\calI_B(q)=0 .
\]
Applying \eqref{eq:variational} to \(U\), we obtain
\begin{equation}\label{eq:nonneg}
                         \calQ_\Om(U)\geq0 .
\end{equation}

\section{Comparison of the Dirichlet integrals}\label{sec:identity}

For \(a<z<1\), equation \eqref{eq:R} gives
\(T'=(\lambda-1)R-zR'\). It follows that
\begin{equation}\label{eq:der}
 (R-1+zT)'=\lambda zR,\qquad (tR^2)'=-2RT,\qquad
 (T+zR-a)'=\lambda R .
\end{equation}
These identities extend to \(z=a\) and \(z=1\) by one-sided limits.
Since \(R(a)=1\) and \(T(a)=0\), Lemma~\ref{lem:R} gives
\[
 RT+zR-a\geq T+zR-a=\lambda\int_a^z R(u)\dd u
                   \geq\lambda(z-a).
\]
Integration of the first two identities in \eqref{eq:der} from \(a\)
to \(z\in[a,1]\) yields
\begin{align}
 \lambda(\tau-tR^2)-2\lambda aq+2(R-1+zT)
 &=2\lambda\int_a^z\bigl(R(u)T(u)+uR(u)-a\bigr)\dd u
 \notag\\
 &\geq\lambda^2 q^2 . \label{eq:E}
\end{align}

\subsection{The energy of the trial functions}
We expand \(\calQ_\Om(F-Y)\) and integrate the terms linear in
\(Y\) over \(C\), \(S\) and \(B\) separately.
The Neumann condition on \(\partial C\) eliminates the contribution
of the first two components on \(C\).

\begin{lemma}\label{lem:energy}
Let \(C\) be the cap chosen in Lemma~\ref{lem:center}.
If \(|B|>0\), then the map \(U\) in \eqref{eq:trial} satisfies
\begin{equation}\label{eq:energy}
 \calQ_\Om(U)<\gamma^2\calQ_C(q)-2\lambda ad
                     +2\lambda\calI_B\bigl(z(R-1)G\bigr).
\end{equation}
\end{lemma}

\begin{proof}
On \(C\), the components of \(RX_\perp\) in \(\xi^\perp\) are
eigenfunctions with eigenvalue \(\lambda\). Thus
\(\calQ_C(F)=\gamma^2\calQ_C(q)\).
On \(S\), \eqref{eq:trial} gives \(|DF|^2=2\) and \(|F|^2=\tau-2aq\).
We subtract the integral over \(B\) and add the integral over \(S\).
Since \(\calI_S(q)=\calI_B(q)-d\), it follows that
\begin{align}
 \calQ_\Om(F)={}&\gamma^2\calQ_C(q)-2\lambda ad \notag\\
 &+\calI_B\bigl(2-\lambda\tau+2\lambda aq-|DF|^2
                         +\lambda tR^2+\lambda\gamma^2 q^2\bigr).
 \label{eq:raw}
\end{align}

By \eqref{eq:point}, \eqref{eq:bochner} and \eqref{eq:source},
we obtain
\begin{equation}\label{eq:Yenergy}
 \calQ_\Om(Y)=\frac{2|S|}{m}-\calI_{\Om^c}(|H|^2+|Y|^2)
                       -\lambda\calI_\Om(|Y|^2).
\end{equation}
The last identity in \eqref{eq:stress} allows us to transfer the
integral of \(2G^2-t|Y|^2\) from \(B\) to \(S\).
Since \(G^2\leq t|Y|^2\) and \(0<t\leq1\) almost everywhere, we have
\begin{align*}
 \calI_B\bigl((1+t^{-1})G^2\bigr)
 &=\calI_B\bigl(t|Y|^2+(t^{-1}-1)G^2\bigr)
                 +\calI_S(2G^2-t|Y|^2)\\
 &\leq\calI_B(|Y|^2)+\calI_S(G^2).
\end{align*}
As \(B\subset\Om^c\), \(S\subset\Om\) and \(\lambda\geq2\),
\eqref{eq:Yenergy} yields
\begin{equation}\label{eq:L}
       \calQ_\Om(Y)\leq\frac{2|S|}{m}-
              \calI_B\bigl(|H|^2+(1+t^{-1})G^2\bigr).
\end{equation}

For the mixed term, put \(M=DF:DY-\lambda F\cdot Y\).
On \(S\), the identities \(DF:DY=1\) and \(F\cdot Y=-aG\) yield
\begin{equation}\label{eq:mixedS}
                  \calI_S(M)=\frac{|S|}{m}+\lambda a\calI_S(G) .
\end{equation}
We test the two eigenfunction equations on \(C\) against the
corresponding components of \(Y\). Only the axial component
contributes, which gives
\[
          \calI_C(M)=\gamma\calI_C(\nabla q\cdot\nabla G-\lambda qG).
\]
Since \(h\in H^2(\sph)\), Green's formula on \(C\) with
\(\nu=-e/\sqrt\tau\) gives the boundary term
\[
 -\frac{\sqrt\tau}{m}\int_{\partial C}G\dd\sigma
 =\frac{\tau}{m}\int_{\partial C}\partial_\nu h\dd\sigma
 =\tau\calI_C(f)=-\frac{\tau|B|}{m} .
\]
The identity \(-\Delta q=2z\) gives the integrand \((2z-\lambda q)G\)
in the interior term. Testing \(\Delta h=f\) against
\(2aq_++(2-\lambda)q_+^2/2\), we obtain
\[
 \calI_C((2z-\lambda q)G)
 =\calI_B\left(2aq+\frac{2-\lambda}{2}q^2\right).
\]
As \(t=\tau-2aq-q^2\), it follows that
\begin{equation}\label{eq:mixedC}
              \calI_C(M)=-\gamma\calI_B\left(t+\frac\lambda2 q^2\right).
\end{equation}

To evaluate \(M\) on \(B\), let \(E_r,E_\phi\) be the unit vectors
in the directions of increasing \(r,\phi\). In \(C\), we have
\[
 D_{E_r}F=(zT+\gamma t)E_r+\sqrt t\,(T-\gamma z)X,\qquad
 D_{E_\phi}F=R E_\phi .
\]
In this frame, the tangential part of \(DF\) has matrix
\(A=\operatorname{diag}(zT+\gamma t,R)\).
Since \(Y\cdot E_r=-G/\sqrt t\) and \(F\cdot Y=(\gamma q-zR)G\),
the Gauss formula gives
\begin{equation}\label{eq:mixedB}
             M=A:H+(T-\gamma z)G+\lambda(zR-\gamma q)G .
\end{equation}

We use \eqref{eq:raw} and \eqref{eq:L} in the expansion
\[
 \calQ_\Om(U)=\calQ_\Om(F)+\calQ_\Om(Y)
          -2\calI_C(M)-2\calI_S(M)+2\calI_B(M).
\]
By \eqref{eq:mixedS}, the two terms in \(|S|/m\) cancel.
Moreover, \(\calI_S(G)=\calI_B(G)\) by \eqref{eq:stress}.
The terms containing \(\lambda G\) in \eqref{eq:mixedS}
and \eqref{eq:mixedB} therefore combine to give
\(2\lambda\calI_B((z(R-1)+(1-\gamma)q)G)\).

On \(B\), the Hessian satisfies \(\tr H=-1\).
Completing the square, we get
\[
 -|H|^2+2A:H=-|H+I-A|^2+|A|^2-2\tr A\leq |A|^2-2\tr A .
\]
For the terms in \((T-\gamma z)G\) and \(qG\), Young's inequality gives
\begin{align*}
 2(T-\gamma z)G&\leq t(T-\gamma z)^2+t^{-1}G^2,\\
 2\lambda(1-\gamma)qG&\leq\lambda^2(1-\gamma)^2q^2+G^2 .
\end{align*}
The terms in \(G^2\) cancel those in \eqref{eq:L}.
Since \(|DF|^2-|A|^2=t(T-\gamma z)^2\) and
\(\tr A=zT+R+\gamma t\), it follows from \eqref{eq:mixedC} that
\begin{align*}
 \calQ_\Om(U)
 &\leq\gamma^2\calQ_C(q)-2\lambda ad+2\lambda\calI_B(z(R-1)G)\\
 &\quad-\calI_B\bigl(\lambda(\tau-tR^2)-2\lambda aq+2(R-1+zT)\bigr)\\
 &\quad+\bigl(\lambda\gamma(1+\gamma)+\lambda^2(1-\gamma)^2\bigr)
          \calI_B(q^2).
\end{align*}
By \eqref{eq:E}, the sum of the last two lines is at most
\begin{equation}\label{eq:strict}
       -\lambda\gamma\bigl(2\lambda-1-\gamma(\lambda+1)\bigr)
                                      \calI_B(q^2)<0 .
\end{equation}
Here \(2\lambda-1-\gamma(\lambda+1)>\lambda-2\geq0\) by
\eqref{eq:d}, and \(\calI_B(q^2)>0\) since \(|B|>0\).
\end{proof}

\subsection{The remaining integral on the cap}
We use the Green function of the sphere to estimate the last term
in \eqref{eq:energy}. The monotonicity of \(z(R-1)\) determines
the sign of the integral over \(B\times B\).

\begin{lemma}\label{lem:green}
For the solution of Poisson's equation with source \eqref{eq:source},
we have
\begin{equation}\label{eq:green}
                       \calI_B(z(R-1)G)\leq\frac{ad}{2} .
\end{equation}
\end{lemma}

\begin{proof}
For \(x,y\in\sph\), write \(z_x=x\cdot\xi\) and \(z_y=y\cdot\xi\).
The Green function identity
\[
           \Delta_x\log(1-x\cdot y)=4\pi\delta_y-1
\]
follows by radial differentiation away from \(y\) and the
singularity \(2\log\operatorname{dist}(x,y)+O(1)\) at \(y\).
The derivative of \(\log(1-x\cdot y)\) in the direction \(e(x)\)
is \((z_x-z_y)/(1-x\cdot y)-z_x\). Since \(|z_x-z_y|\leq|x-y|\)
and \(1-x\cdot y=|x-y|^2/2\), the quotient is bounded in absolute
value by \(2/|x-y|\), which is integrable in either variable
uniformly in the other. Differentiating the potential weakly and
using \(\int_{\sph} f=0\), we obtain
\[
 G(x)=\frac1{4\pi}\int_{\sph}\frac{z_x-z_y}{1-x\cdot y}
                                             f(y)\dd A_y .
\]

Put \(L(z)=z(R(z)-1)\). By Lemma~\ref{lem:R}, \(L\) is
nondecreasing and \(0\leq L\leq a\).
We interchange \(x\) and \(y\) on \(B\times B\). Averaging the two
expressions gives
\[
 -\frac1{8\pi m}\int_B\int_B
     \frac{(L(z_x)-L(z_y))(z_x-z_y)}{1-x\cdot y}
                                      \dd A_y\dd A_x\leq0 .
\]
On \(B\times S\), we have \(z_x>z_y\). Hence
\[
 \calI_B(LG)\leq\frac{a}{4\pi m}\int_B\int_S
              \frac{z_x-z_y}{1-x\cdot y}\dd A_y\dd A_x .
\]
For fixed heights \(z_x>z_y\), integration in either azimuthal
angle over a full circle gives
\[
 \int_0^{2\pi}\frac{z_x-z_y}
   {1-z_xz_y-\sqrt{(1-z_x^2)(1-z_y^2)}\cos\phi}\dd\phi
 =\frac{2\pi(z_x-z_y)}
        {\sqrt{(1-z_xz_y)^2-(1-z_x^2)(1-z_y^2)}}=2\pi .
\]
On the part of \(B\times S\) where \(z_x-a\geq a-z_y\), fix \(x\).
Since \(2a-z_x\leq z_y\leq a\), enlarging each angular section
in \(y\) to a full circle bounds this part of the double integral
by \(2\pi\int_B q\). On the remaining part, fix \(y\) and use
\(a<z_x<2a-z_y\) to obtain the bound \(-2\pi\int_S q\).
Their sum is \(2\pi m d\), which proves \eqref{eq:green}.
\end{proof}

Combining the two preceding lemmas reduces the comparison to the
Dirichlet integral and the squared norm of the axial component of
\(F\) on \(C\).

\begin{proof}[Proof of Theorem~\ref{th:global}]
It suffices to consider the case \(\mu_1(\Om)\geq\lambda\).
We choose the center of \(C\) as in Lemma~\ref{lem:center}.
If \(|C\setminus\Om|>0\), Lemmas~\ref{lem:energy}
and~\ref{lem:green} give
\begin{equation}\label{eq:last}
                \calQ_\Om(U)<\gamma^2\calQ_C(q)-\lambda ad .
\end{equation}
Since \(q=0\) on \(\partial C\) and \(-\Delta q=2z\), integration
by parts gives
\begin{equation}\label{eq:q}
 \calQ_C(q)=2a\calI_C(q)-(\lambda-2)\calI_C(q^2)
           =2ap-(\lambda-2)\frac{4p^2}{3}\leq ap ,
\end{equation}
where the second equality uses
\(\calI_C(q^2)=(2p)^{-1}\int_0^{2p}s^2\dd s\) and the inequality
follows from \eqref{eq:smallR}. Combining \eqref{eq:q} with
\(\gamma<2d/p\) and \(d<p/2\) from \eqref{eq:d}, we obtain
\[
      \gamma^2\calQ_C(q)\leq\frac{4ad^2}{p}\leq2ad\leq\lambda ad .
\]
It follows from \eqref{eq:last} that \(\calQ_\Om(U)<0\),
contrary to \eqref{eq:nonneg}. When \(m=2\pi\), both terms on
the right of \eqref{eq:last} vanish, and the strict inequality
follows from \eqref{eq:strict} with \(\lambda=2\).

Thus \(\mu_1(\Om)\geq\lambda\) implies
\(|\Om\mathbin{\triangle}C|=0\). In this case, the two components
of \(RX_\perp\) in \(\xi^\perp\) have the same means, squared norms
and Dirichlet integrals on \(\Om\) as on \(C\). Using their
restrictions to \(\Om\) as trial functions, we get
\(\mu_1(\Om)\leq\lambda\) from \eqref{eq:rayleigh}.

If \(\Om\) is Lipschitz, the exterior cone condition implies
\(\Om=\operatorname{int}\overline{\Om}\), and the same holds for
\(C\). Since open sets agreeing almost everywhere have the same
closure, \(\Om=C\). Conversely, every cap of radius \(\theta\)
gives equality by rotation invariance.
\end{proof}

\section*{Statements and Declarations}

\subsection*{Funding}
The National Natural Science Foundation of China supported this work
through grant~12501068. The Natural Science Foundation of Zhejiang
Province provided support through grant~LQN25A010001.

\subsection*{Competing interests}
The author declares no competing interests.

\subsection*{Data availability}
The results of this paper are purely theoretical and require no
supporting datasets.

\subsection*{AI assistance}
The author used OpenAI Codex to develop and check the proof, including
the construction of the trial functions in Section~\ref{sec:center}
and the energy estimates in Section~\ref{sec:identity}. Codex also
assisted in drafting and revising the English text and preparing
the \LaTeX{} source.

\begingroup
\linespread{1.0}\selectfont
\setlength{\parskip}{0pt}

\endgroup

\begin{thebibliography}{99}
\setlength{\itemsep}{2pt}
\bibitem{AB}
M. S. Ashbaugh and R. D. Benguria,
\href{https://doi.org/10.1112/jlms/52.2.402}{\emph{Sharp upper bound
to the first nonzero Neumann eigenvalue for bounded domains in spaces
of constant curvature}}, J. London Math. Soc. (2) \textbf{52} (1995),
no.~2, 402--416.
\bibitem{Bandle}
C. Bandle,
\href{https://doi.org/10.1137/0122016}{\emph{Isoperimetric inequality for
some eigenvalues of an inhomogeneous, free membrane}},
SIAM J. Appl. Math. \textbf{22} (1972), no.~2, 142--147.
\bibitem{BLMN}
D. Bucur, R. S. Laugesen, E. Martinet, and M. Nahon,
\href{https://doi.org/10.1007/s00039-025-00721-1}{\emph{Spherical caps
do not always maximize Neumann eigenvalues on the sphere}},
Geom. Funct. Anal. \textbf{35} (2025), no.~5, 1313--1345.
\bibitem{BMN}
D. Bucur, E. Martinet, and M. Nahon,
\href{https://doi.org/10.4310/jdg/1755542131}{\emph{Sharp inequalities
for Neumann eigenvalues on the sphere}}, J. Differential Geom.
\textbf{131} (2025), no.~1, 43--63.
\mbox{\href{https://arxiv.org/abs/2208.11413v1}{arXiv:2208.11413v1}}.
\bibitem{Chavel}
I. Chavel,
\emph{Lowest-eigenvalue inequalities}, in \emph{Geometry of the
Laplace Operator}, Proc. Sympos. Pure Math., vol.~36, American
Mathematical Society, Providence, RI, 1980, 79--89.
\bibitem{CY}
D. Chen and C. Yang,
\emph{Sharp harmonic-mean inequalities for Neumann and Aharonov--Bohm
spectra}, preprint (2026),
\mbox{\href{https://arxiv.org/abs/2609.24488}{arXiv:2609.24488}}.
\bibitem{HLWZ}
H. Hu, M. Liu, Q. Wu, and W. Zou,
\emph{Sharp harmonic-mean bounds for Neumann eigenvalues on Riemannian
surfaces and counterexamples to geodesic ball optimality on
higher-dimensional spheres}, preprint (2026),
\mbox{\href{https://arxiv.org/abs/2609.35360}{arXiv:2609.35360}}.
\bibitem{LL}
J. J. Langford and R. S. Laugesen,
\href{https://doi.org/10.1007/s00208-022-02455-z}{\emph{Maximizers
beyond the hemisphere for the second Neumann eigenvalue}},
Math. Ann. \textbf{386} (2023), no.~3--4, 2255--2281.
\bibitem{Martinet}
E. Martinet,
\href{https://doi.org/10.1016/j.jcp.2024.113002}{\emph{Numerical
optimization of Neumann eigenvalues of domains in the sphere}},
J. Comput. Phys. \textbf{508} (2024), 113002, 26~pp.
\bibitem{PS}
L. Provenzano and A. Savo,
\emph{On the isoperimetric inequality for the first positive Neumann
eigenvalue on the sphere}, preprint (2026),
\mbox{\href{https://arxiv.org/abs/2603.04236}{arXiv:2603.04236}}.
\bibitem{Szego}
G. Szeg\H{o},
\href{https://doi.org/10.1512/iumj.1954.3.53017}{\emph{Inequalities
for certain eigenvalues of a membrane of given area}},
J. Rational Mech. Anal. \textbf{3} (1954), no.~3, 343--356.
\bibitem{Weinberger}
H. F. Weinberger,
\href{https://doi.org/10.1512/iumj.1956.5.55021}{\emph{An isoperimetric
inequality for the \(N\)-dimensional free membrane problem}},
J. Rational Mech. Anal. \textbf{5} (1956), no.~4, 633--636.
\end{thebibliography}
\end{document}